\documentclass[12pt]{amsart}

\usepackage{cite}

\usepackage{amsmath}
\usepackage{amstext}
\usepackage{amssymb}

\usepackage{esint}

\usepackage{amsthm}

\theoremstyle{plain}
\newtheorem{theorem}{Theorem}[section]
\newtheorem{lemma}[theorem]{Lemma}

\theoremstyle{definition}

\newtheorem*{note*}{Note}
\numberwithin{equation}{section}

\usepackage{cite}

\begin{document}


\title[Regularity for Extremal Problems in Bergman Spaces]
{Bergman Space Regularity for Extremal Problems in Bergman Spaces and Lower 
Bounds for certain Bergman Projections}
\author{Timothy Ferguson}
\address{Department of Mathematics\\University of Alabama\\Tuscaloosa, AL}
\email{tjferguson1@ua.edu}

\date{\today}

\begin{abstract}
Let $f$ be in the Bergman space $A^p$ and consider $k = P(|f|^{p-2} f)$, where 
$P$ is the Bergman projection. For certain $p$ and $q$, we prove that 
$\|k\|_{q} \geq C \|F\|^{(p-1)}_{(p-1)q}$, where $\|\cdot\|_s$ is the $A^s$ norm. We 
apply this result to obtain a Bergman space regularity result for extremal problems 
in Bergman spaces. 
\end{abstract}




\maketitle

\section{Introduction} 

For $0 < p < \infty$, the Bergman space $A^p$ is the space of all analytic functions in the unit disc with finite $L^p$ norm. We define 
\[ \|f\|_{A^p} = \left(\int_{\mathbb D} |f(z)|^p \frac{dA(z)}{\pi}\right)^{1/p}\]
For $1 < p < \infty$, it is known that the dual space of $A^p$ is isomorphic to $A^{p'}$, where $p'$ is the conjugate exponent of $p$. This isomorphism is not an isometry, but does give equivalent norms. 
The Bergman projection $P$ is the orthogonal projection from $L^2$ onto $A^2$. 
It is given by 
\[
Pf(z) = \int_{\mathbb{D}} f(\zeta) \frac{1}{(1-z \overline{\zeta})^2} \frac{dA(\zeta)}{\pi}
\]
as is bounded on $L^p$ for $1 < p < \infty$. 
See \cite{D_Ap} for information on the Bergman space. 

Given any $k \in A^{p'}$, we may define $\varphi_k(f) = \int_{\mathbb D} f \overline{k} \frac{dA}{\pi}$. For any nonzero $\phi \in (A^p)^*$, there is a 
unique $f^\star \in A^p$ such that $\|f^\star\|_p = 1$ and such that $\operatorname{Re} \varphi(f^\star)$ is maximized among all $A^p$ functions of unit norm. In this case, we have the relation 
\[ P(|f^\star|^{p-2} f^\star) = k/\|\phi_k\|_{(A^p)^*}.\]
It follows that if we instead take the $A^p$ function $F$ of norm $\|\varphi\|_{(A^p)^*}^{1/(p-1)}$ that maximizes $\operatorname{Re} \varphi(F)$ among all $A^p$ functions of that norm, we will have 
$F = \|\varphi\|_{(A^p)^*}^{1/(p-1)} f^\star$ and 
\[ P(|F|^{p-2} F) = k.\]
In practice, a disadvantage of this formulation is that we often will not know what $\|\varphi\|_{(A^p)^*}$ is without solving the extremal problem. However, the relation involving the Bergman projection is simpler, so we will work with this extremal problem for the rest of the paper. For references to extremal problems, see for example 
\cite{tjf1, tjf-ryabpnoteven, Khavinson_Stessin, Ryabykh}

Khavin's Lemma characterizes the annihilator of the Bergman spaces $A^p$ for $1 < p < \infty$ \cite{Khavinson_Stessin}. By considering $A^p$ as a subset of $L^p$, we can consider the annihilator $(A^p)^\perp$ to be in $L^{p'}$, where $p'$ is the conjugate exponent to $p$. 
Khavin's Lemma says that $g \in (A^p)^\perp$ if and only if $g = \partial u / \partial \overline z$ for some $u \in W_0^{1,q}$. Here $W_0^{1,p'}$ is the set of functions with zero trace in the Sobolev space with one derivative. It is known that $W^{1,p'}_0$ is the closure of $C_0^\infty(\mathbb D)$ in $W^{1,p'}$. 

The Beurling transform $B$ is a singular integral operator defined and bounded 
on $L^p$ of the 
complex plane for $1 < p < \infty$. When applied to a function $u$ of compact 
support, $B u_{\overline z} = u_z$. 
Thus $\|u_z\|_p \leq  C \|u_{\overline{z}}\|_p$. 
See \cite{aim_pde-qc_book} for a reference.

There are many results that say that if the functional kernel $k$ has more regularity than being in $A^{p'}$, then $F$ has additional regularity. For example, 
Ryabykh's theorem \cite{Ryabykh} says that if $k$ is in the Hardy space $H^{p'}$, then $F \in H^p$. 
The present author  \cite{tjf-ryabpnoteven} has extended this result to the case where $k$ is in a Hardy space $H^q$ for 
$p' < q < \infty$. In this case $F \in H^{(p-1)q'}$. 

We will now prove a similar regularity result for Bergman spaces: if $k \in A^q$ for 
$p' < q < \infty$, then $F \in A^{(p-1)q}$, provided that $p$ is close enough to $2$. 

\section{The Result}
\begin{lemma} \label{lemma:fltfprime}
Suppose $f(0) = 0$ and $a > 0$, and that $f'$ is continuous in $[0,a)$. 
Then \[
 \left(\int_0^a |f(x)|^p \, dx \right)^{1/p} \leq p \left( \int_0^a |f'(x)|^p (a-x)^p \, dx\right)^{1/p}.\]
\end{lemma}
\begin{proof}
Assume first that $f'$ is continuous in $[0,a]$. 
Integration by parts gives
$$ \int_0^a |f(x)|^p \, dx \leq p \int_0^a (a-x)|f(x)|^{p-1} |f'(x)| \, dx  $$
where we use the fact that the derivative of an absolute value is bounded by the absolute value of the derivative. 
Now H\"{o}lder's inequality shows the right side of the above inequality is bounded by 
\[ p\left(\int_0^a |f(x)|^p \, dx \right)^{1/p'} \left( \int_0^a |f'(x)|^p (a-x)^p \, dx \right)^{1/p}.\]
Now divide both sides by the first term to see that 
$$ \left(\int_0^a |f(x)|^p \, dx \right)^{1/p} \leq p \left( \int_0^a |f'(x)|^p (a-x)^p \, dx\right)^{1/p}.$$

If $f$ is continuous in $[0,a)$, we can replace $a$ by $a'$ where $0 < a' < a$. 
We get a similar inequality as above with $a'$ in place of $a$. 
Applying the monotone convergence theorem on both sides now gives the result for $a$. 
\end{proof}

\begin{theorem}
Let $P$ be the Bergman projection and let $P_\perp$ be the orthogonal Bergman 
projection, so that $P_\perp g = g - Pg$. Let $\|\cdot\|_q$ denote the $L^q$ norm with 
respect to area measure. 
Let $f$ be holomorphic. 
Then we have 
$\|P_\perp (|f|^{p-2} f)\|_q \leq K_{p,q} \|f\|_q^{p-1}$. 
If $K_{p,q} < 1$, then 
\[ 
|P (|f|^{p-2} f)\|_q \geq (1-K_{p,q}) \|f\|_q^{p-1}.
\]
Moreover, for given $1 < q < \infty$, we can find an $\epsilon > 0$ such that if 
$|p-2| < \epsilon$, then the inequality above holds. 
\end{theorem}  
\begin{proof}
 Consider 
$$ \int_\mathbb D f^{p/2} \overline f^{p/2-1} \partial u/\partial \overline z \, dA$$
where $u$ is smooth and has compact support in the unit disc. Integration by parts shows the above integral equals 
$$ -\int_\mathbb D (p/2-1) |f|^{p-2} \overline{f'} u \, dA.$$
Let $D_x = \{(x,y) \in \mathbb D: |y| \leq 1/\sqrt{2}\}$. Thus $D_x$ is the part of the disc that is within $1/\sqrt 2$ of the $x$-axis.  
Similarly, let $D_y = \{(x,y) \in \mathbb D: |x| \leq 1/\sqrt{2}\}$. 
Then $\mathbb D = D_x \cup D_y$ (although the union is not disjoint).  

Let $\delta_b(x,y) = 1 - \sqrt{x^2 + y^2}$ be the distance from $(x,y)$ to the boundary of the disc. 
Note that the shortest horizontal line segment from $(x,y)$ to the boundary 
intersects the boundary at the point $(\sqrt{1-y^2}, y)$. 
The length of this segment is $\sqrt{1-y^2} - |x|$.  
In $D_x$ we have $\delta_b(x,y) \approx \sqrt{1-y^2} - |x|$.  
In particular, we have 
$C_1(\sqrt{1-y^2}-|x|) \leq \delta_b(x,y) \leq \sqrt{1-y^2}-|x|)$ for some constant $C_1$. 
In $D_y$ we have $\delta_b(x,y) \approx \sqrt{1-x^2} - |y|$ and a similar inequality. 

On $D_x$, define (for $g$ continuous) 
$$I_x g(x,y) = \int_0^x g(t,y) \, dt. $$

Applying Lemma \ref{lemma:fltfprime} gives \begin{equation}\label{eq:Ixbound}
\left|\int_0^a |I_x g(x)|^{q} \, dx \right|^{1/q} \leq q \left| \int_0^{a} |g(x) (a-x)|^{q} \, dx\right|^{1/q}
\end{equation}
for $g$ continuous.

Returning to the above integral, it follows from the fundamental theorem of 
calculus that 
$$ -\int_{D_x} (p/2-1) |f|^{p-2} \overline{f'} u \, dA =   -\int_{D_x} (p/2-1) \partial_x I_x (|f|^{p-2} \overline{f'}) u \, dA. $$

We have that $\|f'(z) \delta_b(z)\|_q \leq C\|f\|_q$ by \cite[Theorem 12]{wang}. 
This means that $\||f|^{p-2} \overline{f'} \delta_b(z)\|_q \leq C \|f\|^{p-1}_q$, 
by Holder's inequality. Here, $C$ depends only on $q$. Therefore, 
$$\| |f|^{p-2} \overline{f'} \delta_b(z) \|_{L^q(D_x)} + \| |f|^{p-2} \overline{f'} \delta_b(z) \|_{L^q(D_y)} \leq C \|f\|_q^{p-1}. $$
But in $D_x$, we have that
$\delta_b \approx \sqrt{1-y^2} - |x|$.
So 
\[ \int_{-1/\sqrt{2}}^{1/\sqrt2} \int_{-\sqrt{1-y^2}}^{\sqrt{1-y^2}} (|f|^{p-2} f' \cdot (\sqrt{1-y^2}-|x|))^{q} \, dx \, dy\]
is bounded by a constant times the $L^{q}$ norm of $|f|^{p-1}$. 
So by inequality \eqref{eq:Ixbound}, we have that 
\begin{equation} \label{eq:IxDx}
 \int_{-1/\sqrt{2}}^{1/\sqrt2} \int_{-\sqrt{1-y^2}}^{\sqrt{1-y^2}} I_x(|f|^{p-2} f')^{q}  \, dx \, dy
 \leq C'_q \|f\|_{(p-1)q}^{p-1},
 \end{equation}
 where $C'_q$ depends only on $q$. 
A similar bound holds with $y$ in place of $x$. 

Now let us again consider the integral 
$$ -\int_{D_x} (p/2-1) |f|^{p-2} \overline{f'} u \, dA =   -\int_{D_x} (p/2-1) \partial_x I_x (|f|^{p-2} \overline{f'}) u \, dA. $$
Integration by parts shows this equals
$$\int_{D_x} (p/2-1)  I_x (|f|^{p-2} \overline{f'}) \partial_x u \, dA.$$
Now this integral is bounded. To see this, note that $\partial_x u$ is bounded in $L^{((p-1)q)'}$ norm by a constant multiple of the maximum of the norms of $u_z$ and $u_{\overline{z}}$. 
Also, 
the norm of $u_z$ is bounded by a constant times the norm of $u_{\overline z}$ by the boundedness of the Beurling transform, as mentioned in the introduction. 
Also, $I_x(|f|^{p-2} \overline{f'}))$ 
is bounded in $L^{q}$ norm by a constant times the the $L^{q}$ norm of $|f|^{p-1}$, by inequality \eqref{eq:IxDx}. 
Thus, 
$$\int_{D_x} |f|^{p-2} f \, \partial u/\partial \overline z \leq |p/2-1| C_q \|f\|_q^{p-1} \|\partial u/\partial \overline z\|_{[(p-1)q]'},$$
where $C_q$ depends only on $q$.

Using the same method for $D_y$, we see that 
\[\int_{D_y} |f|^{p-2} f \, \partial u/\partial \overline z \leq |p/2-1| C_q \|f\|_q^{p-1} \|\partial u/\partial \overline z\|_{[(p-1)q]'}.\]

Khavin's lemma now shows that $\|P_\perp (|f|^{p-2} f)\|_q \leq K_{p,q} \|f\|_q^{p-1}$ where $K_{p,q} = 2|p/2-1|C_q$. Now, notice that for values of $p$ close enough to $2$, we will have that $K_{p,q} < 1$. In this case we can say 
 \[\|P (|f|^{p-2} f)\|_q \geq (1-K_{p,q}) \|f\|_q^{p-1}\]
as long as $\|f\|_q$ is finite. 
\end{proof}

\begin{note*}
Instead of using $I_x$ and $I_y$, one could try using radial derivatives and integrals. However, this makes the integration by parts more complicated. 
\end{note*}

\begin{theorem}
Let $k \in A^{p'}$ be given, and suppose that $k \in A^q$ for $q > p'$. 
Let $F$ be the $A^p$ extremal function for $k$. 
Then if 
$K_{p,q} < 1$ we have that $F \in A^{(p-1)q}$. 
\end{theorem}
\begin{proof}
For $0 < r < 1$, let $k_r$ be the dilation of $k$. Let $F_r$ be the extremal function for $k_r$. (Note $F_r$ is not a dilation of $F$). 
Since $k_r$ is in $H^s$ for all $s < \infty$, so is $F_r$, by extended the extended form of Ryabykh's theorem \cite{tjf-ryabpnoteven}). 
Then $P(|F_r|^{p-2} F_r) = k_r$. 
So $\|F_r\|_{q/(p-1)}^{p-1} \leq (1-K_{p,q})^{-1} \|k_r\|_q$. Not let $r \rightarrow 1$ and use Fatou's lemma and the fact that $F_r \rightarrow F$ in $A^p$, and thus pointwise. 
\end{proof}


\providecommand{\bysame}{\leavevmode\hbox to3em{\hrulefill}\thinspace}
\providecommand{\MR}{\relax\ifhmode\unskip\space\fi MR }
\providecommand{\MRhref}[2]{%
  \href{http://www.ams.org/mathscinet-getitem?mr=#1}{#2}
}
\providecommand{\href}[2]{#2}

\end{document}